%% file: main.tex
\documentclass[10pt]{article}

\usepackage{definitions}

\usepackage{amsmath,amssymb,mathrsfs,amsthm}
\usepackage{bm}
\usepackage[ruled,linesnumbered]{algorithm2e}
\usepackage[numbers,square,sort&compress]{natbib}

\newtheorem{theorem}{Theorem}

\newtheorem{corollary}[theorem]{Corollary}
\newtheorem{lemma}[theorem]{Lemma}

\theoremstyle{definition}
\newtheorem{remark}{Remark}
\theoremstyle{plain}

\DeclareMathOperator*{\argmin}{argmin}
\DeclareMathOperator*{\argmax}{argmax}

\usepackage{xcolor}

\SetCommentSty{mycommfont}
\title{
    On Finite Identification in PDHG for Linear Programming
}
\author{
    Tianhao Liu\thanks{
        Shanghai Jiao Tong University, Antai College of Economics and Management (\{tianhao.liu, ddge\}@sjtu.edu.cn).
    }
    \and Haihao Lu\thanks{
        MIT, Sloan School of Management (haihao@mit.edu).
    }
    \and Dongdong Ge\footnotemark[1]
}
\date{}

\begin{document}
\include{macros}

\maketitle

\begin{abstract}
    We resolve an open question about finite identification in the primal-dual hybrid gradient method (PDHG) for linear programming. With fixed step sizes, every primal variable that converges to zero reaches it in finitely many iterations and stays there. The difficulty arises at degenerate indices, where the dual slack also tends to zero. Using a new proof framework based on generating functions, we show that once PDHG identifies all strictly complementary indices, both quantities remain exactly zero at every degenerate index. This gives an example of finite identification without the nondegeneracy assumption typically used in proofs based on partial smoothness. After identification, PDHG reduces to solving a fixed linear system. The resulting bound on the local linear convergence rate is independent of the global sharpness constant and helps explain the rapid convergence observed in practice. For infeasible or unbounded problems, the PDHG basis still stabilizes in finite time.
\end{abstract}

% Keywords: Linear programming, Degeneracy, PDHG
% MSC: 90C05
% Primary: 90C05 — Linear programming

\section{Introduction} \label{sec:intro}

For decades, solvers for linear programs (LPs) have relied on the simplex method introduced by \citet{dantzig1951maximization} and on interior-point methods (IPMs)~\citep{karmarkar1984new}. More recently, the primal-dual hybrid gradient method (PDHG)~\citep{chambolle2011first} has become the basis for several first-order LP solvers~\citep{applegate2021practical,lu2025cupdlp,lu2025cupdlpx,lu2023cupdlpc,li2026dpdlp}. Commercial solvers such as COPT, FICO~Xpress, Gurobi, and Artelys~Knitro now offer PDHG-based methods, as do open-source packages including Google~OR-Tools, HiGHS, and NVIDIA~cuOpt.

The three methods handle variable bounds differently. The simplex method keeps nonbasic variables at their bounds and updates the basis with each pivot. IPMs follow the central path toward a strictly complementary solution, revealing which member of each primal-dual pair vanishes~\citep{ye1992finite}. PDHG enforces the bounds by projection as its iterates trace a piecewise spiral trajectory~\citep{liu2026new}.

For PDHG applied to an LP in standard form, a basic question has remained open.
\begin{center}
\emph{If a primal variable converges to zero, must it reach zero in finitely many iterations and stay there?}
\end{center}

Existing linear convergence guarantees for PDHG~\citep{lu2022infimal,applegate2023faster} do not settle this question. A variable can approach zero at a geometric rate without ever reaching it. Even if a projection sets it to zero, the next step can make it positive again. In this paper, we prove that the answer is yes for PDHG with fixed step sizes. After finitely many iterations, every primal iterate has exactly the same zero coordinates as the limit. We call this property \emph{finite identification} of the active set.

Once the active set stabilizes, PDHG reduces to solving a fixed linear system. This helps explain why PDHG often converges much faster in practice than global bounds predict. \citet{applegate2023faster} proved global linear convergence of restarted PDHG, the method underlying PDLP~\citep{applegate2021practical}. \citet{lu2024restarted} established a similar guarantee for restarted Halpern PDHG, which is used in cuPDLPx~\citep{lu2025cupdlpx}. Both analyses estimate sharpness using the global Hoffman constant of the LP optimality system. This estimate can involve exponentially many submatrices. A single ill-conditioned submatrix can make the rate bound exponentially pessimistic, even if the iterates never encounter the corresponding active set~\citep{lu2025geometry}.

\citet{lu2025geometry} showed that even partial identification yields a sharper rate bound for PDHG without restarts. They proved that PDHG identifies all \emph{strictly complementary} indices in finite time. At each such index, either the primal variable or its dual slack has a positive limit. After this partial identification, the rate bound depends on the local sharpness of a homogeneous system of linear inequalities. This local constant can be arbitrarily larger than the global one and can be estimated without examining exponentially many submatrices. \citet{lu2024restarted} extended this analysis to restarted Halpern PDHG and obtained an accelerated local linear convergence rate.

At a strictly complementary index, identification follows directly from convergence. A variable with a positive limit is eventually positive. If the variable tends to zero, its dual slack has a positive limit. PDHG subtracts a fixed positive multiple of the slack from the variable before projecting onto the nonnegative half-line. The input to the projection therefore has a negative limit, so the projection eventually returns zero at every step.

The question left open by \citet{lu2025geometry} concerns the \emph{degenerate} indices, where both the variable and its slack tend to zero. The input to the projection also tends to zero, but its limit tells us nothing about its sign. It could stay positive or change sign infinitely often. Finite identification requires us to show that the input is eventually nonpositive.

Classical results on finite identification based on \emph{partial smoothness}~\citep{lewis2002active,hare2004identifying,drusvyatskiy2014optimality} typically exclude this case through a nondegeneracy assumption. For LP, the assumption requires strict complementarity at the limit of the iterates. Even when an LP admits a strictly complementary solution, PDHG often converges to a degenerate one~\citep{lu2025geometry}.

Our main result (Theorem~\ref{thm:finite-pdhg-feas}) shows that PDHG identifies the entire primal-dual partition \emph{without any nondegeneracy assumption}. Identifying the degenerate indices takes no additional iterations. Once PDHG has permanently identified the strictly complementary indices, both the primal variable and its dual slack remain exactly zero at every degenerate index. The identification bound of \citet{lu2025geometry} therefore applies to the entire partition. For infeasible or unbounded LPs, we show that the PDHG basis still stabilizes in finite time (Theorem~\ref{thm:finite-pdhg-infeas}).

Our proof uses a new argument based on \emph{generating functions}. Starting at the iteration when PDHG identifies the strictly complementary indices, we form two power series for each degenerate index. One records the primal variable and the other the amount added by the projection. The primal-dual updates imply that both series converge for every positive argument and tend to zero as the argument tends to infinity. Since the coefficients are nonnegative, even one positive coefficient would contradict this limit. All coefficients must therefore vanish, and the primal update forces the dual slack to vanish as well. We believe this argument may extend to restarted Halpern variants of PDHG~\citep{lu2024restarted}, including the reflected variant used in cuPDLPx~\citep{lu2025cupdlpx}.

For an LP with an optimal solution, identification fixes the active variables at zero. The remaining variables evolve without projection, so we can bound the local linear convergence rate using the smallest positive singular value of the reduced constraint matrix. In Remarks~\ref{rem:local-rate}--\ref{rem:random-data} following Theorem~\ref{thm:finite-pdhg-feas}, we derive explicit rate bounds for totally unimodular LPs, including discrete optimal transport problems, and explain why the reduction to a linear system requires neither random data nor a unique optimal basis.

\subsection{Related Work} \label{sec:rel-work}

\paragraph{Development of PDHG for LP.}

PDHG originated in image processing~\citep{zhu2008efficient,esser2010general,chambolle2011first}. For LP, PDLP combines restarted PDHG~\citep{applegate2023faster} with preconditioning and adaptive step sizes~\citep{applegate2021practical}. Google OR-Tools provides a multithreaded CPU implementation~\citep{applegate2026pdlp}. GPU solvers include cuPDLP.jl~\citep{lu2025cupdlp}, cuPDLP-C~\citep{lu2023cupdlpc}, cuPDLPx~\citep{lu2024restarted,lu2025cupdlpx}, and HPR-LP~\citep{chen2026hprlp}. MPAX runs on CPUs, GPUs, and TPUs~\citep{lu2024mpax}. D-PDLP distributes the computation across multiple GPUs~\citep{li2026dpdlp}.

\paragraph{Finite Identification in PDHG for LP.}

\citet{lu2025geometry} bounded the number of PDHG iterations needed to identify the strictly complementary indices. For infeasible LPs, \citet{applegate2024infeasibility} proved finite identification assuming a nondegenerate limiting ray. For restarted Halpern PDHG and its reflected variant, \citet{lu2024restarted} improved the bound in~\citep{lu2025geometry} and proved partial identification for infeasible or unbounded LPs without the nondegeneracy assumption on the ray. \citet{liu2026new} characterized the spiral trajectory of PDHG while its basis stays fixed. Theorem~\ref{thm:finite-pdhg-feas} shows that the basis changes only finitely many times. To our knowledge, this is the first proof of full identification for PDHG on LPs without a nondegeneracy assumption.

\paragraph{General Theory of Finite Identification.}

Early work on constrained optimization studied when iterates reach a smooth surface containing the solution and remain there~\citep{burke1988identification,wright1993identifiable}. \citet{lewis2002active} introduced \emph{partial smoothness} to describe functions that are smooth along such a surface. For partly smooth sets, the usual nondegeneracy condition requires the limiting normal to lie in the relative interior of the normal cone~\citep{hare2004identifying,drusvyatskiy2014optimality}. \citet{lewis2022partial} extended this framework to mappings that include the saddle-point operators used in primal-dual splitting methods.

Under suitable nondegeneracy assumptions, finite identification holds for dual averaging~\citep{lee2012manifold}, operator splitting methods~\citep{liang2017activity,liang2017local,liang2018local}, and variance-reduced stochastic gradient methods~\citep{poon2018local}. In model selection, a related relative interior condition is known as the \emph{irrepresentable condition}~\citep{fadili2019model}. When it fails, mirror stratification bounds the active set that the iterates can identify~\citep{fadili2018sensitivity,fadili2019model}. For convex problems with functional constraints, \citet{diaz2026active} proved partial identification for a broad class of primal-dual methods.

\section{Finite Identification in PDHG with Degeneracy} \label{sec:finite-pdhg}

\subsection{Preliminaries}

\paragraph{Notation.}

% Several commonly used notations are listed below. 
We use bold letters for vectors, matrices, and vector- or matrix-valued functions. Let $\xbf_j$ be the $j$-th component of vector $\xbf$, and $\xbf_\Jcal$ the subvector indexed by $\Jcal$. Let $\Abf_{j}$ be the $j$-th column of matrix $\Abf$, and $\Abf_\Jcal$ the submatrix formed by the columns indexed by $\Jcal$. We denote by $\Abf_{\Ical,\Jcal}$ the submatrix of $\Abf$ with row indices $\Ical$ and column indices $\Jcal$. The inequality $\xbf \geq \ybf$ is understood elementwise, i.e., $\xbf_{i} \geq \ybf_{i}$ for all $i$. We use $\zerobf$ and $\onebf$ for vectors or matrices of zeros and ones, respectively, and $\Ibf$ for the identity matrix, with dimensions clear from context. We use $\|\cdot\|_\ell$ for the vector $\ell$-norm and $\|\cdot\|_2$ for the matrix spectral norm. Let $\xbf^{(k)}$ denote the $k$-th iterate. The operator $\proj_{\Omegabf}$ denotes the Euclidean projection onto the set $\Omegabf$.

\subsubsection{PDHG for LP}

Consider the standard LP
\begin{equation} \label{prob:lp}
\begin{aligned}
    \min\ & \cbf^\top \xbf \\
    \st\  & \Abf \xbf = \bbf \\
          & \xbf \geq \zerobf,
\end{aligned}
\end{equation}
where $\Abf \in \Rbb^{m\times n}$, $\cbf \in \Rbb^n$, $\bbf \in \Rbb^m$. PDHG solves the LP~\eqref{prob:lp} by iterating
\begin{equation} \label{eq:pdhg-iter}
    \begin{aligned}
        \xbf^{(k+1)} & = \proj_{\Rbb_+^n} \left(\xbf^{(k)} - \tau (\cbf - \Abf^\top \ybf^{(k)}) \right), \\
        \ybf^{(k+1)} & = \ybf^{(k)} + \sigma(\bbf - \Abf(2\xbf^{(k+1)} - \xbf^{(k)})),
    \end{aligned}
\end{equation}
where the step sizes $\tau,\sigma > 0$ satisfy $\tau\sigma \|\Abf\|_2^2 < 1$ to ensure convergence. 
% If the LP admits an optimal solution, PDHG will converge linearly to an optimal primal-dual solution pair $(\xbf^*, \ybf^*)$ \citep{alacaoglu2022convergence,applegate2023faster,lu2022infimal}.

For primal-dual feasible LPs, Lemma~\ref{lem:r-linear-pdhg} shows the linear convergence of PDHG.
\begin{lemma}[R-linear convergence of PDHG for LP] \label{lem:r-linear-pdhg}
    Suppose LP~\eqref{prob:lp} admits a primal-dual optimal solution. PDHG iterates converge R-linearly to their limit $(\xbf^*, \ybf^*)$, i.e., there exist $C > 0$ and $\rho \in (0, 1)$ such that for every $k \geq 0$,
    \[
        \left\| (\xbf^{(k)}, \ybf^{(k)}) - (\xbf^*, \ybf^*) \right\|_2 \leq C\rho^k.
    \]
\end{lemma}
Note that Lemma~\ref{lem:r-linear-pdhg} follows from the argument of \citet[Theorem 1(b)]{lu2025geometry}, with norm-equivalence constants adjusted to the present step sizes. To refine the convergence analysis of PDHG, \citet{lu2025geometry} established finite identification of the strictly complementary indices at the PDHG limit. More formally, denoting the dual slacks by $\sbf = \cbf - \Abf^\top \ybf$, they defined
\[
    \begin{aligned}
        B_+^* & = \left\{ i: \xbf_i^* > 0, \sbf_i^* = 0 \right\}, \\ 
        B_0^* & = \left\{ i: \xbf_i^* = 0, \sbf_i^* = 0 \right\}, \\ 
        N^*   & = \left\{ i: \xbf_i^* = 0, \sbf_i^* > 0 \right\}, 
    \end{aligned}
    % \begin{aligned}
    %     B_+^* & = \left\{ i: \xbf_i^* > 0, \cbf_i - \Abf_i^\top \ybf^* = 0 \right\}, \\ 
    %     B_0^* & = \left\{ i: \xbf_i^* = 0, \cbf_i - \Abf_i^\top \ybf^* = 0 \right\}, \\ 
    %     N^*   & = \left\{ i: \xbf_i^* = 0, \cbf_i - \Abf_i^\top \ybf^* > 0 \right\}, 
    % \end{aligned}
\]
and proved that PDHG identifies $B_+^*$ and $N^*$ in finitely many iterations.
% However, they commented that ``\emph{the set $B_0^*$ may not be identifiable by PDHG iterates due to the degeneracy of the problem.}'' Surprisingly, we show that finite identification by vanilla PDHG extends even to the degenerate set $B_0^*$.

\subsubsection{Spiral Behavior of PDHG}

To characterize the geometry of the PDHG trajectory, \citet{liu2026new} defined the PDHG basis at each iterate $(\xbf^{(k)}, \ybf^{(k)})$, which reflects whether the projection is active on each coordinate, by
\begin{equation} \label{eq:pdhg-basis}
    \begin{aligned}
        B_k & = \left\{ i: \xbf_i^{(k)} > 0 \right\} \cup \left\{ i: \xbf_i^{(k)} = 0, \sbf_i^{(k)} \leq 0 \right\}, \\
        N_k & = \left\{ i: \xbf_i^{(k)} = 0, \sbf_i^{(k)} > 0 \right\},
    \end{aligned}
    % \begin{aligned}
    %     B_k & = \left\{ i: \xbf_i^{(k)} > 0 \right\} \cup \left\{ i: \xbf_i^{(k)} = 0, \cbf_i - \Abf_i^\top \ybf^{(k)} \leq 0 \right\} \\
    %     N_k & = \left\{ i: \xbf_i^{(k)} = 0, \cbf_i - \Abf_i^\top \ybf^{(k)} > 0 \right\}
    % \end{aligned}
\end{equation}
and demonstrated that, when the PDHG basis remains fixed, the PDHG iterates exhibit spiral behavior. More specifically, the PDHG trajectory consists of two orthogonal components, a damped rotation around the spiral center and a forward movement along the spiral ray.

For a fixed PDHG basis $(B, N)$, the spiral center is determined by two ordinary least squares (OLS) problems
\begin{equation} \label{eq:spiral-center}
    \begin{aligned}
        (\xbf_\vbf)_B &\in \argmin_{\tilde{\xbf}_B}
        \|\Abf_B \tilde{\xbf}_B - \bbf\|_2,
        \qquad (\xbf_\vbf)_N = \zerobf, \\
        \ybf_\vbf &\in \argmin_{\tilde{\ybf}}
        \|\Abf_B^\top \tilde{\ybf} - \cbf_B\|_2.
    \end{aligned}
\end{equation}
Among all OLS minimizers, PDHG selects those closest to the
current primal and dual points, respectively.
The corresponding spiral ray direction is given by the scaled OLS residuals
\begin{equation} \label{eq:spiral-ray}
    \begin{aligned}
        (\vbf_\xbf)_B &= -\tau(\cbf_B-\Abf_B^\top\ybf_\vbf),
        \qquad (\vbf_\xbf)_N = \zerobf, \\
        \vbf_\ybf &= \sigma(\bbf-\Abf_B(\xbf_\vbf)_B).
    \end{aligned}
\end{equation}
The spiral ray direction is uniquely determined by the PDHG
basis, even when the OLS minimizers are nonunique.

\subsubsection{Infeasibility Detection by PDHG}

For infeasible or unbounded LPs, PDHG diverges by approaching a ray direction $\vbf = (\vbf_\xbf, \vbf_\ybf)$ satisfying
\[
    \cbf^\top \vbf_\xbf \leq 0, \vbf_\xbf \geq \zerobf, \Abf \vbf_\xbf = \zerobf,
    \qquad \bbf^\top\vbf_\ybf \geq 0, \Abf^\top \vbf_\ybf \leq \zerobf.
\]
Define
\[
    \begin{aligned}
        B_\vbf & = \left\{ i : (\vbf_\xbf)_i > 0, \Abf_i^\top \vbf_\ybf = 0 \right\}, \\
        I_\vbf & = \left\{ i : (\vbf_\xbf)_i = 0, \Abf_i^\top \vbf_\ybf = 0 \right\}, \\
        N_\vbf & = \left\{ i : (\vbf_\xbf)_i = 0, \Abf_i^\top \vbf_\ybf < 0 \right\}.
    \end{aligned}
\]
Lemma~\ref{lem:infeas-nondegen-pdhg} restates the result of \citet{applegate2024infeasibility} on infeasibility detection by PDHG, which relates its asymptotic ray behavior to a feasible auxiliary LP.
\begin{lemma}[Infeasibility detection of PDHG for LP {\cite[Theorem~4.6, Proposition~4.7]{applegate2024infeasibility}}] \label{lem:infeas-nondegen-pdhg}
    For every initial point, there exist $(\xbf^*, \ybf^*)$ and $\vbf = (\vbf_\xbf, \vbf_\ybf)$ such that
    \[
        \left\| (\xbf^{(k)}, \ybf^{(k)}) - (\xbf^*, \ybf^*) - k(\vbf_\xbf, \vbf_\ybf)  \right\|_2 \to 0.
    \]
    If the primal or dual LP is infeasible, then $\vbf \neq \zerobf$. Moreover, there exists $K$ such that for every $k \geq K$, the corrected iterate $(\xbf^{(k)} - k\vbf_\xbf, \ybf^{(k)} - k\vbf_\ybf)$ is generated by PDHG applied to the feasible auxiliary LP~\eqref{prob:infeas-aux-lp} and converges to a saddle point $(\xbf^*, \ybf^*)$.
    \begin{equation} \label{prob:infeas-aux-lp}
        \begin{aligned}
            \min\ & \left( \cbf_{B_\vbf} + (\vbf_\xbf)_{B_\vbf} / \tau \right)^\top \xbf_{B_\vbf} + \cbf_{I_\vbf}^\top \xbf_{I_\vbf} + \cbf_{N_\vbf}^\top \xbf_{N_\vbf} \\
            \st\ & \Abf_{B_\vbf} \xbf_{B_\vbf} + \Abf_{I_\vbf} \xbf_{I_\vbf} + \Abf_{N_\vbf} \xbf_{N_\vbf} = \bbf - \vbf_\ybf / \sigma \\
            & \xbf_{I_\vbf} \geq \zerobf, \xbf_{N_\vbf} = \zerobf.
        \end{aligned}
    \end{equation}
\end{lemma}

\subsection{Finite Identification in PDHG for Primal-Dual Feasible LPs}

In this section, we show that, for primal-dual feasible LPs, the PDHG iterates identify the entire index partition $(B_+^*, B_0^*, N^*)$ in finitely many iterations, as stated in Theorem~\ref{thm:finite-pdhg-feas}. We later extend this finite identification result to infeasible or unbounded LPs.
\begin{theorem} \label{thm:finite-pdhg-feas}
    Suppose LP~\eqref{prob:lp} admits a primal-dual optimal solution. There exists $K$ such that for every $k \geq K$, the PDHG iterates satisfy
    \[
        \xbf_{B_+^*}^{(k)} > \zerobf,
        \qquad \xbf_{B_0^*}^{(k)} = \zerobf, \sbf_{B_0^*}^{(k)} = \zerobf,
        \qquad \xbf_{N^*}^{(k)} = \zerobf, \sbf_{N^*}^{(k)} > \zerobf.
        % \qquad \xbf_{B_0^*}^{(k)} = \zerobf, \cbf_{B_0^*} - \Abf_{B_0^*}^\top \ybf^{(k)} = \zerobf,
        % \qquad \xbf_{N^*}^{(k)} = \zerobf, \cbf_{N^*} - \Abf_{N^*}^\top \ybf^{(k)} > \zerobf.
    \]
    Consequently, the PDHG basis~\eqref{eq:pdhg-basis} changes finitely many times and eventually becomes $(B_k, N_k) = (B^*, N^*)$ where $B^* = B_+^*\cup B_0^*$.
\end{theorem}

\begin{remark}[Local linear convergence after identification] \label{rem:local-rate}
For $k\geq K$, the variables on $N^*$ stay fixed at zero, and the projection in~\eqref{eq:pdhg-iter} leaves the update on $B^*$ unchanged. PDHG therefore reduces to solving the fixed linear system
\[
    \Abf_{B^*}\xbf_{B^*}=\bbf,\qquad
    \Abf_{B^*}^{\top}\ybf=\cbf_{B^*},\qquad
    \xbf_{N^*}=\zerobf.
\]
The limit is the solution closest to the current iterate and can be computed from the two OLS problems in~\eqref{eq:spiral-center}. If $\Abf_{B^*}=\zerobf$, the iterates are already stationary. Otherwise, suppose $\tau=\sigma=1/(2\|\Abf\|_2)$. The closed-form expression for the iterates~\citep{liu2026new} gives a local R-linear convergence factor
\[
    \rho_{\mathrm{loc}}
    = \sqrt{1-\frac{\bigl(\sigma_{\min}^+(\Abf_{B^*})\bigr)^2}{4\|\Abf\|_2^2}}
    \leq 1-\frac{\bigl(\sigma_{\min}^+(\Abf_{B^*})\bigr)^2}{8\|\Abf\|_2^2},
\]
where $\sigma_{\min}^+(\Abf_{B^*})$ denotes the smallest positive singular value of $\Abf_{B^*}$.
\end{remark}

\begin{remark}[Totally unimodular LPs and optimal transport] \label{rem:tu-rate}
Suppose $\Abf$ is totally unimodular and $r=\rank(\Abf_{B^*})>0$. With the step sizes in Remark~\ref{rem:local-rate}, we have
\[
    \rho_{\mathrm{loc}} \leq 1-\frac{1}{8m^2\|\Abf\|_2^2}.
\]
Indeed, the inverse of any nonsingular $r\times r$ submatrix of $\Abf_{B^*}$ has entries in $\{0,\pm1\}$ and hence spectral norm at most $r$. Singular value interlacing then gives $\sigma_{\min}^+(\Abf_{B^*})\geq 1/r\geq 1/m$.

For discrete optimal transport with $p$ sources and $q$ destinations, the standard constraint matrix is totally unimodular with $m=\|\Abf\|_2^2=p+q$~\citep{lu2024pdot}. Independently of the costs and marginals, we obtain
\[
    \rho_{\mathrm{loc}} \leq 1-\frac{1}{8(p+q)^3}.
\]
For totally unimodular LPs, applying restarted PDHG to the reduced system after identification gives a local iteration bound with a factor of $m$, compared with $m^{5/2}$ in the global bound of \citet{hinder2024worst}.
\end{remark}

\begin{remark}[Basis identification and random data] \label{rem:random-data}
For random LPs, \citet{xiong2026high} proved a high-probability polynomial-time bound for restarted PDHG by separately bounding the time to identify a unique optimal basis and the time to converge on that basis. For standard PDHG, Theorem~\ref{thm:finite-pdhg-feas} shows that the reduction to a fixed linear system in Remark~\ref{rem:local-rate} requires neither random data nor a unique optimal basis. Even at a degenerate limit, the PDHG basis stabilizes, although $\Abf_{B^*}$ may be rectangular or rank deficient. The time to identify the basis and the conditioning of the resulting system remain instance dependent.
\end{remark}

The rest of this section presents the proof of Theorem~\ref{thm:finite-pdhg-feas}. We first sketch the argument. We then establish partial identification and geometric decay in Section~\ref{sec:partial-decay} and prove a convergence criterion for generating functions in Section~\ref{sec:gf-convergence}. In Section~\ref{sec:main-proof}, we combine these results to identify the degenerate indices and bound the number of iterations needed for full identification.

\paragraph{Proof sketch.}

Suppose PDHG correctly identifies $B_+^*$ and $N^*$ from iteration $K$ onward. Why must it also identify $B_0^*$ by iteration $K$? At each degenerate index, we track the primal variable and the projection residual, the amount the projection adds to the tentative update. Both are nonnegative. If both vanish for every $k\geq K$, the primal update forces the dual slack to vanish as well.

For either sequence $a^{(k)}$, the generating function bounds every term at once. Whenever $t>1$ and the series converges, we have
\[
    0\leq a^{(K+i)}\leq a^{(K+i)}t^i
    \leq \sum_{j=0}^{\infty} a^{(K+j)}t^j = F(t),
    \qquad i\geq 0.
\]
Thus, if we can let $t\to\infty$ and show that $F(t)\to 0$, every term must be zero, including $a^{(K)}$.

By Lemma~\ref{lem:geo-decay}, the PDHG errors and projection residuals decay geometrically at a rate $0<\rho<1$. Their generating functions have radii of convergence at least $1/\rho>1$. We can therefore sum the recurrence~\eqref{eq:pdhg-iter-rewrite} for $1<t<1/\rho$ and eliminate the dual variables and the coordinates in $B_+^*$ to obtain
\[
    \Kbf(t)\pbf(t)+\qbf(t)=\hbf(t).
\]
Here $\pbf$ and $\qbf$ collect the generating functions of the primal variables and projection residuals on $B_0^*$, respectively. The residual term in~\eqref{eq:eliminate-w} carries a factor of $t(t-1)$, which vanishes at $t=1$. For $t>1$, we can divide by this positive factor and obtain a positive definite matrix $\Kbf(t)$.

Why can we let $t$ tend to infinity? Suppose the smallest radius of convergence among the components of $\pbf$ and $\qbf$ were finite, say $R>1$. Lemma~\ref{lem:spd} gives positive weights that prevent cancellation in the equations near $R$. Lemma~\ref{lem:inf-converge-rad} uses these weights and the analyticity of $\Kbf$ and $\hbf$ at $R$ to bound the derivatives of $\pbf$ and $\qbf$. These bounds force the series to converge past $R$, a contradiction. Thus the identity holds for every $t>1$.

As $t\to\infty$, $\Kbf(t)$ tends to a positive definite matrix. The right-hand side grows at most linearly before division by $t(t-1)$, so $\hbf(t)$ tends to zero. Applying Lemma~\ref{lem:spd} again, now to the limiting matrix, bounds every component of $\pbf(t)$ and $\qbf(t)$ by a constant times $\|\hbf(t)\|_1$. The coefficient bound above then gives full identification from iteration $K$ onward.

\subsubsection{Partial Identification and Geometric Decay} \label{sec:partial-decay}
Once PDHG identifies the strictly complementary indices, the projection can change the update on $B^*$ only at degenerate indices. Lemma~\ref{lem:geo-decay} isolates this correction in $\rbf^{(k)}$ and relates it to the primal error $\ubf^{(k)}$ and the step $\wbf^{(k)}=-\tau\sbf_{B^*}^{(k)}$ before projection.
\begin{lemma} \label{lem:geo-decay}
    Suppose LP~\eqref{prob:lp} admits a primal-dual optimal solution. Let
    \[
        \ubf^{(k)} = \xbf_{B^*}^{(k)} - \xbf_{B^*}^*,
        % \qquad \vbf^{(k)} = \ybf^{(k)} - \ybf^*,
        \qquad \wbf^{(k)} = \tau \Abf_{B^*}^\top (\ybf^{(k)} - \ybf^*),
        \qquad \rbf^{(k)} = \xbf_{B^*}^{(k+1)} - (\xbf_{B^*}^{(k)} - \tau \sbf_{B^*}^{(k)} ).
    \]
    There exists $K > 0$ such that for every $k \geq K$,
    \begin{equation} \label{eq:pdhg-iter-rewrite}
        \begin{aligned}
            \ubf^{(k+1)} & = \ubf^{(k)} + \wbf^{(k)} + \rbf^{(k)}, \\
            \wbf^{(k+1)} & = \wbf^{(k)} - \tau\sigma\Abf_{B^*}^\top\Abf_{B^*}(2\ubf^{(k+1)} - \ubf^{(k)}),
        \end{aligned}
    \end{equation}
    where $\zerobf \preceq \tau\sigma\Abf_{B^*}^\top\Abf_{B^*} \prec \Ibf$, $\ubf_{B_0^*}^{(k)} \geq \zerobf$, $\rbf_{B_+^*}^{(k)} = \zerobf$, and $\rbf_{B_0^*}^{(k)} \geq \zerobf$. Moreover, the sequences $\{\ubf^{(k)}\}_{k\geq K}$, $\{\wbf^{(k)}\}_{k\geq K}$, and $\{\rbf^{(k)}\}_{k\geq K}$ decay geometrically.
\end{lemma}
\begin{proof}
    Convergence of PDHG gives $\xbf_{B_+^*}^{(k)} > \zerobf$ for all sufficiently large $k$. For $i \in N^*$, eventually $\sbf^{(k)}_i \geq \sbf^*_i/2$ and $\xbf_i^{(k)} \leq \tau \sbf^*_i/2$, so the next projection sets $\xbf_i^{(k+1)}$ to zero, and this coordinate remains zero thereafter. On this tail, the primal updates on $B_+^*$ are unaffected by the projection (thus $\rbf_{B_+^*}^{(k)} = \zerobf$), and the primal variables on $N^*$ remain at their bounds. Using $\Abf\xbf^* = \bbf$ and $\sbf_{B^*}^* = \zerobf$, we have
    \[
        \begin{aligned}
            \ubf^{(k+1)} & = \xbf_{B^*}^{(k+1)} - \xbf_{B^*}^* \\
            & = (\xbf_{B^*}^{(k)} - \tau \sbf_{B^*}^{(k)} ) + \rbf^{(k)} - \xbf_{B^*}^* \\
            % & = (\xbf_{B^*}^{(k)} - \xbf_{B^*}^*) + \tau (\sbf_{B^*}^* - \sbf_{B^*}^{(k)}) + \rbf^{(k)} \\
            & = \ubf^{(k)} + \wbf^{(k)} + \rbf^{(k)},
        \end{aligned}
    \]
    and
    \[
        \begin{aligned}
            \wbf^{(k+1)} & = \tau \Abf_{B^*}^\top (\ybf^{(k+1)} - \ybf^*) \\
            & = \tau \Abf_{B^*}^\top (\ybf^{(k)} + \sigma (\bbf - \Abf(2\xbf^{(k+1)} - \xbf^{(k)})) - \ybf^*) \\
            % & = \tau \Abf_{B^*}^\top ((\ybf^{(k)} - \ybf^*) + \sigma (\Abf\xbf^* - \Abf(2\xbf^{(k+1)} - \xbf^{(k)}))) \\
            % & = \wbf^{(k)} - \tau \sigma \Abf_{B^*}^\top \Abf(2(\xbf^{(k+1)} - \xbf^*) - (\xbf^{(k)} - \xbf^*)) \\
            & = \wbf^{(k)} - \tau \sigma \Abf_{B^*}^\top \Abf_{B^*}(2\ubf^{(k+1)} - \ubf^{(k)}).
        \end{aligned}
    \]
    The step size condition gives $\tau\sigma\|\Abf_{B^*}\|_2^2 \leq \tau\sigma\|\Abf\|_2^2 < 1$, so $\zerobf \preceq \tau\sigma\Abf_{B^*}^\top\Abf_{B^*} \prec \Ibf$.
    
    Since $\xbf_{B_0^*}^* = \zerobf$, we have $\ubf_{B_0^*}^{(k)} = \xbf_{B_0^*}^{(k)} \geq \zerobf$. The projection onto the nonnegative orthant also gives $\rbf_{B_0^*}^{(k)} \geq \zerobf$. Moreover, by Lemma~\ref{lem:r-linear-pdhg}, the sequences $\{\ubf^{(k)}\}_{k\geq K}$ and $\{\wbf^{(k)}\}_{k\geq K}$ decay geometrically. The geometric decay of $\{\rbf^{(k)}\}_{k\geq K}$ comes from
    \[
        \|\rbf^{(k)}\|_2 \leq \|\ubf^{(k+1)}\|_2 + \|\ubf^{(k)}\|_2 + \|\wbf^{(k)}\|_2.
    \]
\end{proof}

\subsubsection{Convergence of Generating Functions} \label{sec:gf-convergence}

The off-diagonal entries of a positive definite matrix can have either sign. In the identity $\Kbf(t)\pbf(t)+\qbf(t)=\hbf(t)$, this allows cancellation even when $\pbf(t)$ and $\qbf(t)$ are nonnegative. Lemma~\ref{lem:spd} gives a way to combine the rows so that every component of $\pbf(t)$ and $\qbf(t)$ has a strictly positive coefficient.

\begin{lemma} \label{lem:spd}
    For every real symmetric positive definite matrix $\Hbf$, there exists $\vbf > \zerobf$ with $\Hbf \vbf > \zerobf$.
\end{lemma}
\begin{proof}
    Consider the minimizer of the convex quadratic program $\min_{\tilde{\vbf}\geq\onebf} \tilde{\vbf}^\top \Hbf \tilde{\vbf} / 2$. By feasibility and the first-order optimality conditions, it satisfies $\tilde{\vbf} > \zerobf$ and $\Hbf\tilde{\vbf} \geq\zerobf$. For sufficiently small $\epsilon > 0$, set $\vbf = \tilde{\vbf} + \epsilon \Hbf^{-1} \onebf$. Then we have $\vbf > \zerobf$ and $\Hbf\vbf > \zerobf$.
\end{proof}

Lemma~\ref{lem:inf-converge-rad} uses these weights to rule out a finite radius of convergence. If the smallest radius were $R<\infty$, the weighted identity would bound all derivatives just to the left of $R$. Nonnegativity then lets us use these bounds to sum the original series at a point to the right of $R$.

\begin{lemma} \label{lem:inf-converge-rad}
    Consider vector sequences $\{\pbf^{(k)}\}$ and $\{\qbf^{(k)}\}$ with $\pbf^{(k)}, \qbf^{(k)} \geq \zerobf$. Define their generating functions by
    \[
        \pbf(t) = \sum_{k=0}^{\infty} \pbf^{(k)} t^k,
        \qquad \qbf(t) = \sum_{k=0}^{\infty} \qbf^{(k)} t^k,
    \]
    and assume that each component series has a radius of convergence greater than $1$. Let $\Kbf$ and $\hbf$ be real-analytic matrix- and vector-valued functions, respectively, on $(1, \infty)$, with $\Kbf(t)$ symmetric positive definite throughout the interval. Suppose that
    \begin{equation} \label{eq:identity}
        \Kbf(t)\pbf(t) + \qbf(t) = \hbf(t)
    \end{equation}
    for every $t > 1$ at which both power series converge. Then all component series of $\pbf$ and $\qbf$ have infinite radii of convergence, and \eqref{eq:identity} holds for every $t > 1$.
\end{lemma}

\begin{proof}
    Let $R > 1$ be the smallest radius of convergence among the component series of $\pbf$ and $\qbf$. Suppose for contradiction that $R < \infty$. Then the identity~\eqref{eq:identity} holds on $(1, R)$. By Lemma~\ref{lem:spd}, choose $\vbf > \zerobf$ with $\vbf^\top \Kbf(R) > \zerobf$. Since $\Kbf$ is real analytic on $(1,\infty)$ and $1 < R < \infty$, it is continuous at $R$. Thus, there exist $\epsilon \in (0, R - 1)$ and $\delta > 0$ such that, for $t \in (R-\epsilon, R)$, all entries of $\vbf$ and $\vbf^\top \Kbf(t)$ are bounded below by $\delta$. Since
    \[
        \frac{\mathrm{d}^n \pbf(t)}{\mathrm{d}t^n} = \sum_{k=n}^{\infty} \frac{k!}{(k-n)!} \pbf^{(k)} t^{k-n},
        \qquad \frac{\mathrm{d}^n \qbf(t)}{\mathrm{d}t^n} = \sum_{k=n}^{\infty} \frac{k!}{(k-n)!} \qbf^{(k)} t^{k-n},
    \]
    all derivatives of $\pbf$ and $\qbf$ are nonnegative on $(R-\epsilon, R)$. Let
    \[
        F_n(t) = \left\| \frac{\mathrm{d}^n \pbf(t)}{\mathrm{d}t^n} \right\|_1 + \left\| \frac{\mathrm{d}^n \qbf(t)}{\mathrm{d}t^n} \right\|_1.
    \]
    Differentiating \eqref{eq:identity} $n$ times and applying the Leibniz rule give
    \[
        \Kbf(t) \frac{\mathrm{d}^n \pbf(t)}{\mathrm{d}t^n} + \frac{\mathrm{d}^n \qbf(t)}{\mathrm{d}t^n} = \frac{\mathrm{d}^n\hbf(t)}{\mathrm{d}t^n} - \sum_{j=1}^{n}\binom{n}{j} \frac{\mathrm{d}^j\Kbf(t)}{\mathrm{d}t^j} \frac{\mathrm{d}^{n-j}\pbf(t)}{\mathrm{d}t^{n-j}}.
    \]
    After left multiplication by $\vbf^\top$, the left-hand side is at least $\delta F_n(t)$ by nonnegativity of the derivatives. Bounding the right-hand side by the triangle and H\"older inequalities gives
    \begin{equation} \label{eq:identity-ineq}
        \delta F_n(t) \leq \left|\vbf^\top \frac{\mathrm{d}^n \hbf(t)}{\mathrm{d}t^n} \right| + \sum_{j=1}^{n} \binom{n}{j} \left\| \vbf^\top \frac{\mathrm{d}^j \Kbf(t)}{\mathrm{d}t^j} \right\|_\infty F_{n-j}(t).
    \end{equation}

    By the real analyticity of $\Kbf$ and $\hbf$, we can choose $\alpha > 0$ large enough that the Taylor series of all entries of $\vbf^\top \Kbf$ and of $\vbf^\top\hbf$ about $R$ converge absolutely at $R + 2/\alpha$. Let $C^\prime > 0$ bound their absolute sums there. For every $t$ such that $|t - R| \leq 1/\alpha$ and every $k \geq j \geq 0$, the binomial theorem gives
    \[
        \binom{k}{j} |t-R|^{k-j} (1/\alpha)^{j} \leq (|t - R| + 1/\alpha)^k \leq (2/\alpha)^k.
    \]
    Differentiating the Taylor series of $\vbf^\top \hbf$ term by term and applying the triangle inequality and the above bound, we obtain
    \[
        \frac{1}{j!} \left|\vbf^\top\frac{\mathrm{d}^j\hbf(t)}{\mathrm{d}t^j}\right|
        \leq \sum_{k=j}^{\infty} \frac{1}{k!} \left|\vbf^\top\frac{\mathrm{d}^k\hbf(R)}{\mathrm{d}t^k}\right| \binom{k}{j} |t - R|^{k-j}
        \leq \alpha^j \sum_{k=j}^{\infty} \frac{1}{k!} \left|\vbf^\top\frac{\mathrm{d}^k\hbf(R)}{\mathrm{d}t^k}\right| (2/\alpha)^{k}
        \leq C^\prime \alpha^j.
    \]
    The same estimate holds for each entry of $\vbf^\top\Kbf$. Thus, after shrinking $\epsilon$ if necessary so that $\epsilon \leq 1/\alpha$, we have, for every $j\geq 0$ and every $t\in(R-\epsilon,R)$,
    \[
        \max\left\{
            \left|\vbf^\top\frac{\mathrm{d}^j\hbf(t)}{\mathrm{d}t^j}\right|,
            \left\|\vbf^\top\frac{\mathrm{d}^j\Kbf(t)}{\mathrm{d}t^j}\right\|_\infty
        \right\}
        \leq C^\prime j!\alpha^j.
    \]
    Set $f_n(t)=F_n(t)/n!$ and $D=C^\prime/\delta$. Dividing \eqref{eq:identity-ineq} by $\delta n!$ gives
    \[
        f_n(t) \leq D\alpha^n + D \sum_{j=1}^{n} \alpha^j f_{n-j}(t).
    \]

    We claim that $f_n(t) \leq D[\alpha(1+D)]^n$ for every $t \in (R-\epsilon, R)$. The bound holds for $n=0$. For $n\geq 1$, the induction hypothesis gives
    \[
        f_n(t) \leq D\alpha^n + D \sum_{j=1}^{n} \alpha^j f_{n-j}(t)
        \leq D\alpha^n + D \sum_{j=1}^{n} \alpha^j D[\alpha(1+D)]^{n-j}
        % \leq D\alpha^n + D \sum_{j=1}^{n} \alpha^n D[(1+D)]^{n-j}
        % = D\alpha^n [1 + D\frac{1 - (1+D)^{n}}{1 - (1 + D)}]
        % = D\alpha^n [1 + (1+D)^{n} - 1]
        = D [\alpha (1+D)]^{n}.
    \]

    Fix $\eta \in (0, 1/[\alpha(1+D)])$ and choose $t \in (R-\epsilon, R)$ sufficiently close to $R$ so that $t + \eta > R$. Since the coefficients of $\pbf$ are nonnegative, Tonelli's theorem allows us to interchange the sums, giving
    \[
        \sum_{k=0}^{\infty} \pbf^{(k)} (t + \eta)^k
        = \sum_{k=0}^{\infty} \sum_{n=0}^{k} \binom{k}{n} \pbf^{(k)} t^{k-n} \eta^n
        = \sum_{n=0}^{\infty} \sum_{k=n}^{\infty} \binom{k}{n} \pbf^{(k)} t^{k-n} \eta^n
        = \sum_{n=0}^{\infty} \frac{1}{n!} \frac{\mathrm{d}^n \pbf(t)}{\mathrm{d}t^n} \eta^n.
    \]
    The bound on $f_n(t)$ gives
    \[
        \sum_{n=0}^{\infty} \frac{1}{n!} \left\| \frac{\mathrm{d}^n \pbf(t)}{\mathrm{d}t^n} \right\|_1 \eta^n
        \leq \sum_{n=0}^{\infty} \frac{F_n(t)}{n!} \eta^n
        = \sum_{n=0}^{\infty} f_n(t) \eta^n
        \leq \sum_{n=0}^{\infty} D[\alpha(1+D)]^n \eta^n
        = \frac{D}{1 - \alpha(1 + D)\eta}.
    \]
    Thus, the power series defining $\pbf$ converges at $t + \eta$. The same holds for $\qbf$. Since $t + \eta > R$, this contradicts the definition of $R$ as the smallest radius of convergence. Therefore, $R = \infty$.
\end{proof}

\subsubsection{Finite Identification of Degenerate Coordinates} \label{sec:main-proof}

\begin{proof}[Proof of Theorem~\ref{thm:finite-pdhg-feas}]
    Suppose $B_0^*$ is nonempty. Otherwise, the conclusion already follows from Lemma~\ref{lem:geo-decay}. With $K$ as in Lemma~\ref{lem:geo-decay}, define the generating functions
    \[
        \ubf(t) = \sum_{j=0}^{\infty} \ubf^{(K+j)} t^{j},
        \qquad \wbf(t) = \sum_{j=0}^{\infty} \wbf^{(K+j)} t^{j},
        \qquad \rbf(t) = \sum_{j=0}^{\infty} \rbf^{(K+j)} t^{j}.
    \]
    By Lemma~\ref{lem:geo-decay}, the norms of the coefficients of $t^j$ in all three series are bounded by $C\rho^j$ for some $C>0$ and $0<\rho<1$. Thus the series converge absolutely for $|t|<1/\rho$. We work first on the nonempty interval $1<t<1/\rho$.

    Setting $k=K+j$ in \eqref{eq:pdhg-iter-rewrite}, multiplying by $t^{j + 1}$, and summing over $j \geq 0$, we have
    \[
        \begin{aligned}
            (1 - t)\ubf(t) - \ubf^{(K)} & = t (\wbf(t) + \rbf(t)), \\
            (1 - t)\wbf(t) - \wbf^{(K)} & = - \tau\sigma\Abf_{B^*}^\top\Abf_{B^*} ((2-t)\ubf(t) - 2\ubf^{(K)}).
        \end{aligned}
    \]
    Eliminating $\wbf(t)$ yields
    \begin{equation} \label{eq:eliminate-w}
        % (1 - t)^2\ubf(t) - (1 - t)\ubf^{(K)} + t(1 - t)\wbf(t) - t\wbf^{(K)} = t(1 - t) (\wbf(t) + \rbf(t)) - \tau\sigma\Abf_{B^*}^\top\Abf_{B^*} t ((2-t)\ubf(t) - 2\ubf^{(K)})
        % \left[\tau\sigma\Abf_{B^*}^\top\Abf_{B^*} t(2-t) + (1 - t)^2\right] \ubf(t) - t(1 - t) \rbf(t) = \left[ (1 - t) - \tau\sigma\Abf_{B^*}^\top\Abf_{B^*} 2t \right] \ubf^{(K)} + t\wbf^{(K)}
        \Qbf(t) \ubf(t) + t(t - 1) \rbf(t) = \gbf(t),
    \end{equation}
    where
    \[
        \Qbf(t) = \tau\sigma\Abf_{B^*}^\top\Abf_{B^*} + \left[ \Ibf - \tau\sigma\Abf_{B^*}^\top\Abf_{B^*} \right] (1 - t)^2,
        \qquad \gbf(t) = \left[ (1 - t)\Ibf + 2t \tau\sigma\Abf_{B^*}^\top\Abf_{B^*} \right] \ubf^{(K)} + t\wbf^{(K)}.
    \]
    For every $t > 1$, $\Qbf(t) \succ \zerobf$. Since $\rbf_{B_+^*}^{(k)} = \zerobf$ for every $k\geq K$, we write \eqref{eq:eliminate-w} in its matrix form (if $B_+^*$ is empty, we omit the terms involving $B_+^*$)
    \[
        \begin{bmatrix}
            \Qbf_{B_+^*, B_+^*}(t) & \Qbf_{B_+^*, B_0^*}(t) \\
            \Qbf_{B_0^*, B_+^*}(t) & \Qbf_{B_0^*, B_0^*}(t)
        \end{bmatrix}
        \begin{bmatrix}
            \ubf_{B_+^*}(t) \\
            \ubf_{B_0^*}(t)
        \end{bmatrix}
        +
        t(t-1)
        \begin{bmatrix}
            \zerobf \\
            \rbf_{B_0^*}(t)
        \end{bmatrix}
        =
        \begin{bmatrix}
            \gbf_{B_+^*}(t) \\
            \gbf_{B_0^*}(t)
        \end{bmatrix},
    \]
    and eliminating $\ubf_{B_+^*}(t)$ gives
    \[
        \Kbf(t)\ubf_{B_0^*}(t) + \rbf_{B_0^*}(t) = \hbf(t),
    \]
    where
    \[
        \begin{aligned}
            \Kbf(t) & = \frac{\Qbf_{B_0^*, B_0^*}(t) - \Qbf_{B_0^*, B_+^*}(t)\Qbf_{B_+^*, B_+^*}^{-1}(t)\Qbf_{B_+^*, B_0^*}(t)}{t(t-1)}, \\
            \hbf(t) & = \frac{\gbf_{B_0^*}(t) - \Qbf_{B_0^*, B_+^*}(t)\Qbf_{B_+^*, B_+^*}^{-1}(t)\gbf_{B_+^*}(t)}{t(t-1)}.
        \end{aligned}
    \]
    For $t>1$, the numerator of $\Kbf(t)$ is a positive definite Schur complement and the denominator $t(t-1)$ is positive. Thus $\Kbf(t)\succ\zerobf$. Both $\Kbf$ and $\hbf$ are real analytic on $(1,\infty)$.

    Set $\pbf(t)=\ubf_{B_0^*}(t)$ and $\qbf(t)=\rbf_{B_0^*}(t)$. Their coefficients are nonnegative by Lemma~\ref{lem:geo-decay}. The identity $\Kbf(t)\pbf(t)+\qbf(t)=\hbf(t)$ holds on $(1,1/\rho)$, so by real analyticity it holds throughout the common interval of convergence to the right of $1$. If both series converge at a finite right endpoint, the identity holds there as well by monotone convergence. Lemma~\ref{lem:inf-converge-rad} now shows that all component series of $\pbf$ and $\qbf$ have infinite radii of convergence. We can therefore let $t\to\infty$ in this identity.

    Let $\Gbf = \Ibf - \tau\sigma\Abf_{B^*}^\top\Abf_{B^*} \succ \zerobf$. As $t\to\infty$, we have $\Qbf(t)/[t(t-1)] \to \Gbf$. By the continuity of the Schur complement,
    \[
        \lim_{t\to\infty} \Kbf(t) = \Kbf_{\infty} = \Gbf_{B_0^*, B_0^*} - \Gbf_{B_0^*, B_+^*}\Gbf_{B_+^*, B_+^*}^{-1}\Gbf_{B_+^*, B_0^*} \succ \zerobf.
    \]
    Similarly, $\Qbf_{B_0^*, B_+^*}(t)\Qbf_{B_+^*, B_+^*}^{-1}(t) = O(1)$, which, together with $\gbf(t) = O(t)$, gives $\hbf(t) = O(1/t)$.

    By Lemma~\ref{lem:spd}, there exists $\vbf > \zerobf$ such that $\vbf^\top \Kbf_\infty > \zerobf$. For sufficiently large $t$, every component of $\vbf$ and $\vbf^\top \Kbf(t)$ is bounded below by a common constant $\delta > 0$. Thus, as $t \to \infty$,
    \[
        0 \leq \delta (\|\ubf_{B_0^*}(t)\|_1 + \|\rbf_{B_0^*}(t)\|_1) \leq \vbf^\top \hbf(t) = O(1/t).
    \]
    Since both generating functions have nonnegative coefficients and tend to zero as $t \to \infty$, all their coefficients must vanish. Thus, for every $k \geq K$, $\ubf_{B_0^*}^{(k)} = \rbf_{B_0^*}^{(k)} = \zerobf$, and \eqref{eq:pdhg-iter-rewrite} then gives $\wbf_{B_0^*}^{(k)} = \zerobf$. Therefore, we have
    \[
        \xbf_{B_0^*}^{(k)} = \ubf_{B_0^*}^{(k)} = \zerobf,
        \qquad \sbf_{B_0^*}^{(k)} = \cbf_{B_0^*} - \Abf_{B_0^*}^\top \ybf^{(k)} = - \wbf_{B_0^*}^{(k)}/\tau = \zerobf.
    \]
    Together with the finite identification of $B_+^*$ and $N^*$ in Lemma~\ref{lem:geo-decay}, this establishes finite identification of the entire index partition.
\end{proof}

The proof of Theorem~\ref{thm:finite-pdhg-feas} shows that if PDHG correctly identifies $B_+^*$ and $N^*$ at every iteration from $K$ onward, then $B_0^*$ is also correctly identified. Consequently, the identification bound of \citet[Theorem~2]{lu2025geometry} applies to the entire partition $(B_+^*, B_0^*, N^*)$. In Corollary~\ref{cor:identify-bound}, we give an alternative identification bound based on the linear convergence of PDHG.
\begin{corollary} \label{cor:identify-bound}
    Suppose LP~\eqref{prob:lp} admits a primal-dual optimal solution. Let $C > 0$ and $\rho \in (0, 1)$ be constants in the R-linear convergence of PDHG from Lemma~\ref{lem:r-linear-pdhg}. Set
    \[
        \eta_* = \frac{1}{2} \min \left\{ \min_{i\in B_+^*}\xbf_i^*, \tau \min_{i\in N^*} \sbf_i^*, \frac{1}{\|\Abf\|_2} \min_{i\in N^*} \sbf_i^* \right\},
    \]
    with empty minima and division by zero interpreted as $+\infty$. Then PDHG identifies the entire partition $(B_+^*, B_0^*, N^*)$ at every iteration
    \[
        k \geq K = 1 + \left\lceil \frac{\log \max \{1, C/\eta_*\}}{\log (1/\rho)} \right\rceil.
    \]
\end{corollary}

\begin{proof}
    For $k \geq K - 1$, R-linear convergence of PDHG gives $\| (\xbf^{(k)}, \ybf^{(k)}) - (\xbf^*, \ybf^*) \|_2 \leq C\rho^k \leq \eta_*$. Thus, we have $\xbf_{B_+^*}^{(k)} > \zerobf$, $\sbf_{N^*}^{(k)} \geq \sbf_{N^*}^*/2 > \zerobf$, and $\xbf_{N^*}^{(k)} \leq \tau \sbf_{N^*}^*/2$. The update at step $k$ therefore gives $\xbf_{N^*}^{(k+1)} = \zerobf$; the same inequality then keeps these coordinates at zero. The proof of Theorem~\ref{thm:finite-pdhg-feas} then gives $\xbf_{B_0^*}^{(k)} = \sbf_{B_0^*}^{(k)} = \zerobf$ for every $k\geq K$, completing the proof.
\end{proof}

The bound of \citet{lu2025geometry} depends quadratically on the inverse nondegeneracy metric and involves a local sharpness constant, whereas ours depends logarithmically on the inverse of the corresponding metric but involves the global linear convergence parameters of PDHG. With the other parameters fixed, near-degeneracy increases both identification bounds. A comparison of their tightness is beyond the scope of this discussion.

\subsection{Finite Identification in PDHG for Infeasible or Unbounded LPs}

We now allow infeasible or unbounded LPs. \citet{applegate2024infeasibility} showed that PDHG can also reveal primal or dual infeasibility through its diverging ray behavior and that under a nondegeneracy assumption (i.e., strict complementarity on $I_\vbf$), it identifies the index partition associated with the ray in finitely many iterations. Here we establish finite identification without this assumption in Theorem~\ref{thm:finite-pdhg-infeas}.

\begin{theorem} \label{thm:finite-pdhg-infeas}
    Suppose the LP is infeasible or unbounded. Let $(B_\vbf, I_\vbf, N_\vbf)$ be the partition induced by the ray direction $\vbf$, and let $(B_+^*, B_0^*, N^*)$ be the partition of $I_\vbf$ induced by the limiting saddle point of the auxiliary LP~\eqref{prob:infeas-aux-lp}. There exists $K$ such that for every $k \geq K$, the PDHG basis~\eqref{eq:pdhg-basis} satisfies $(B_k, N_k) = (B^* \cup B_\vbf, N^* \cup N_\vbf)$ where $B^* = B_+^* \cup B_0^*$. 
\end{theorem}

\begin{proof}
    By Lemma~\ref{lem:infeas-nondegen-pdhg} and the definitions of $B_\vbf$ and $N_\vbf$, we have $\xbf_i^{(k)} \to +\infty$ for $i \in B_\vbf$, and $\sbf_i^{(k)} \to +\infty$ for $i \in N_\vbf$. The auxiliary LP~\eqref{prob:infeas-aux-lp} fixes the variables on $N_\vbf$ at $\zerobf$, so the corrected iterates eventually satisfy $\xbf_{N_\vbf}^{(k)} - k(\vbf_\xbf)_{N_\vbf} = \zerobf$. Since $(\vbf_\xbf)_{N_\vbf} = \zerobf$, we have $\xbf_{N_\vbf}^{(k)} = \zerobf$. Thus $B_\vbf \subseteq B_k$ and $N_\vbf \subseteq N_k$ for all sufficiently large $k$.

    The proof of Theorem~\ref{thm:finite-pdhg-feas} extends to the $I_\vbf$ block of the feasible auxiliary LP~\eqref{prob:infeas-aux-lp}: PDHG updates the free coordinates without projection and keeps the fixed coordinates at $\zerobf$. Since $(\vbf_\xbf)_{I_\vbf} = \zerobf$ and $\Abf_{I_\vbf}^\top \vbf_\ybf = \zerobf$, it follows that $B^* \subseteq B_k$ and $N^* \subseteq N_k$ for all sufficiently large $k$.
\end{proof}

Once the PDHG basis has stabilized, we can further distinguish $B^*$ from $B_\vbf$ within $B_k$, and $N^*$ from $N_\vbf$ within $N_k$. To do so, we compute the ray direction $\vbf$ from the stabilized basis $(B, N) = (B_k, N_k)$ using \eqref{eq:spiral-center} and \eqref{eq:spiral-ray}. The signs of $\vbf_\xbf$ and $\Abf^\top \vbf_\ybf$ determine the ray partition $(B_\vbf, I_\vbf, N_\vbf)$, and then $B^* = B \setminus B_\vbf$ and $N^* = N \setminus N_\vbf$.

\section{Conclusion} \label{sec:conclu}

In this paper, we establish finite identification of the entire primal-dual index partition by PDHG, resolving the open problem raised by \citet{lu2025geometry} on the identification of degenerate indices. Our results cover both primal-dual feasible LPs and infeasible or unbounded LPs without any nondegeneracy assumption. The key to our analysis is the asymptotic behavior of generating functions associated with the degenerate indices.

\section*{Acknowledgments}
This work was initiated and carried out in part during Tianhao Liu's visit to Haihao Lu at the University of Chicago Booth School of Business.

Tianhao Liu and Dongdong Ge are partially supported by the National Natural Science Foundation of China (NSFC) under grants 72225009, 72688301, 72394360, and 72394365.

% \section*{Declarations}
% This work is not supported by any funding and there is no conflict of interest as far as the authors know.

% \bibliographystyle{amsplain}
% \setcitestyle{numbers}
\bibliographystyle{plainnat}
\bibliography{ref}

% \newpage
% \appendix

\end{document}

%% file: macros.tex
\global\long\def\inprod#1#2{\left\langle #1,#2\right\rangle }%
\global\long\def\inner#1#2{\langle#1,#2\rangle}%
\global\long\def\binner#1#2{\big\langle#1,#2\big\rangle}%
\global\long\def\norm#1{\Vert#1\Vert}%
\global\long\def\bnorm#1{\big\Vert#1\big\Vert}%
\global\long\def\Bnorm#1{\Big\Vert#1\Big\Vert}%
\global\long\def\red#1{\textcolor{red}{#1}}%
\global\long\def\blue#1{\textcolor{blue}{#1}}%

\global\long\def\brbra#1{\big(#1\big)}%
\global\long\def\Brbra#1{\Big(#1\Big)}%
\global\long\def\rbra#1{(#1)}%

\global\long\def\sbra#1{[#1]}%
\global\long\def\bsbra#1{\big[#1\big]}%
\global\long\def\Bsbra#1{\Big[#1\Big]}%
\global\long\def\abs#1{\vert#1\vert}%
\global\long\def\babs#1{\big\vert#1\big\vert}%

\global\long\def\cbra#1{\{#1\}}%
\global\long\def\bcbra#1{\big\{#1\big\}}%
\global\long\def\Bcbra#1{\Big\{#1\Big\}}%
\global\long\def\vertiii#1{\left\vert \kern-0.25ex  \left\vert \kern-0.25ex  \left\vert #1\right\vert \kern-0.25ex  \right\vert \kern-0.25ex  \right\vert }%
\global\long\def\matr#1{\bm{#1}}%
\global\long\def\til#1{\tilde{#1}}%
\global\long\def\wtil#1{\widetilde{#1}}%
\global\long\def\wh#1{\widehat{#1}}%
\global\long\def\mcal#1{\mathcal{#1}}%
\global\long\def\mbb#1{\mathbb{#1}}%
\global\long\def\mtt#1{\mathtt{#1}}%
\global\long\def\ttt#1{\texttt{#1}}%
\global\long\def\dtxt{\textrm{d}}%
\global\long\def\bignorm#1{\bigl\Vert#1\bigr\Vert}%
\global\long\def\Bignorm#1{\Bigl\Vert#1\Bigr\Vert}%
\global\long\def\rmn#1#2{\mathbb{R}^{#1\times#2}}%
\global\long\def\deri#1#2{\frac{d#1}{d#2}}%
\global\long\def\pderi#1#2{\frac{\partial#1}{\partial#2}}%
\global\long\def\limk{\lim_{k\rightarrow\infty}}%
\global\long\def\trans{\textrm{T}}%
\global\long\def\onebf{\mathbf{1}}%
\global\long\def\oneds{\mathds{1}}%
\global\long\def\Bbb{\mathbb{B}}%
\global\long\def\hbf{\mathbf{h}}%
\global\long\def\zerobf{\mathbf{0}}%
\global\long\def\zero{\bm{0}}%
% expectation

\global\long\def\Euc{\mathrm{E}}%
\global\long\def\Expe{\mathbb{E}}%
\global\long\def\rank{\mathrm{rank}}%
\global\long\def\range{\mathrm{range}}%
\global\long\def\diam{\mathrm{diam}}%
\global\long\def\epi{\mathrm{epi} }%
\global\long\def\inte{\operatornamewithlimits{int}}%
\global\long\def\dist{\operatornamewithlimits{dist}}%
\global\long\def\proj{\operatorname{Proj}}%
\global\long\def\cov{\mathrm{Cov}}%
\global\long\def\argmin{\operatornamewithlimits{argmin}}%
\global\long\def\argmax{\operatornamewithlimits{argmax}}%
\global\long\def\tr{\operatornamewithlimits{tr}}%
\global\long\def\dis{\operatornamewithlimits{dist}}%
\global\long\def\sign{\operatornamewithlimits{sign}}%
\global\long\def\prob{\mathrm{Prob}}%
\global\long\def\st{\operatornamewithlimits{s.t.}}%
\global\long\def\dom{\mathrm{dom}}%
\global\long\def\prox{\mathrm{prox}}%
\global\long\def\diag{\mathrm{diag}}%
\global\long\def\mathand{\mathrm{and}}%
\global\long\def\aleq{\overset{(a)}{\leq}}%
\global\long\def\aeq{\overset{(a)}{=}}%
\global\long\def\ageq{\overset{(a)}{\geq}}%
\global\long\def\bleq{\overset{(b)}{\leq}}%
\global\long\def\beq{\overset{(b)}{=}}%
\global\long\def\bgeq{\overset{(b)}{\geq}}%
\global\long\def\cleq{\overset{(c)}{\leq}}%
\global\long\def\ceq{\overset{(c)}{=}}%
\global\long\def\cgeq{\overset{(c)}{\geq}}%
\global\long\def\dleq{\overset{(d)}{\leq}}%
\global\long\def\deq{\overset{(d)}{=}}%
\global\long\def\dgeq{\overset{(d)}{\geq}}%
\global\long\def\eleq{\overset{(e)}{\leq}}%
\global\long\def\eeq{\overset{(e)}{=}}%
\global\long\def\egeq{\overset{(e)}{\geq}}%
\global\long\def\fleq{\overset{(f)}{\leq}}%
\global\long\def\feq{\overset{(f)}{=}}%
\global\long\def\fgeq{\overset{(f)}{\geq}}%
\global\long\def\gleq{\overset{(g)}{\leq}}%
\global\long\def\as{\textup{a.s.}}%
\global\long\def\ae{\textup{a.e.}}%
\global\long\def\Var{\operatornamewithlimits{Var}}%
\global\long\def\clip{\operatorname{clip}}%
\global\long\def\conv{\operatorname{conv}}%
\global\long\def\Cov{\operatornamewithlimits{Cov}}%
\global\long\def\raw{\rightarrow}%
\global\long\def\law{\leftarrow}%
\global\long\def\Raw{\Rightarrow}%
\global\long\def\Law{\Leftarrow}%
\global\long\def\vep{\varepsilon}%
\global\long\def\dom{\operatornamewithlimits{dom}}%
\global\long\def\tsum{{\textstyle {\sum}}}%
\global\long\def\Cbb{\mathbb{C}}%
\global\long\def\Ebb{\mathbb{E}}%
\global\long\def\Fbb{\mathbb{F}}%
\global\long\def\Nbb{\mathbb{N}}%
\global\long\def\Rbb{\mathbb{R}}%
\global\long\def\Sbb{\mathbb{S}}%
\global\long\def\extR{\widebar{\mathbb{R}}}%
\global\long\def\Pbb{\mathbb{P}}%
\global\long\def\Zbb{\mathbb{Z}}%
\global\long\def\Mrm{\mathrm{M}}%
\global\long\def\Acal{\mathcal{A}}%
\global\long\def\Bcal{\mathcal{B}}%
\global\long\def\Ccal{\mathcal{C}}%
\global\long\def\Dcal{\mathcal{D}}%
\global\long\def\Ecal{\mathcal{E}}%
\global\long\def\Fcal{\mathcal{F}}%
\global\long\def\Gcal{\mathcal{G}}%
\global\long\def\Hcal{\mathcal{H}}%
\global\long\def\Ical{\mathcal{I}}%
\global\long\def\Jcal{\mathcal{J}}%
\global\long\def\Omegabf{\mathbf{\Omega}}%
\global\long\def\Kcal{\mathcal{K}}%
\global\long\def\Lcal{\mathcal{L}}%
\global\long\def\Mcal{\mathcal{M}}%
\global\long\def\Ncal{\mathcal{N}}%
\global\long\def\Ocal{\mathcal{O}}%
\global\long\def\Pcal{\mathcal{P}}%
\global\long\def\Rcal{\mathcal{R}}%
\global\long\def\Scal{\mathcal{S}}%
\global\long\def\Tcal{\mathcal{T}}%
\global\long\def\Xcal{\mathcal{X}}%
\global\long\def\Ycal{\mathcal{Y}}%
\global\long\def\Zcal{\mathcal{Z}}%
\global\long\def\i{i}%
% Use bold text symbol for vector and matrix

\global\long\def\abf{\mathbf{a}}%
\global\long\def\bbf{\mathbf{b}}%
\global\long\def\cbf{\mathbf{c}}%
\global\long\def\fbf{\mathbf{f}}%
\global\long\def\qbf{\mathbf{q}}%
\global\long\def\gbf{\mathbf{g}}%
\global\long\def\ebf{\mathbf{e}}%
\global\long\def\lambf{\bm{\lambda}}%
\global\long\def\alphabf{\bm{\alpha}}%
\global\long\def\sigmabf{\bm{\sigma}}%
\global\long\def\Sigmabf{\bm{\Sigma}}%
\global\long\def\thetabf{\bm{\theta}}%
\global\long\def\deltabf{\bm{\delta}}%
\global\long\def\lbf{\mathbf{l}}%
\global\long\def\rbf{\mathbf{r}}%
\global\long\def\ubf{\mathbf{u}}%
\global\long\def\pbf{\mathbf{\mathbf{p}}}%
\global\long\def\vbf{\mathbf{v}}%
\global\long\def\wbf{\mathbf{w}}%
\global\long\def\xbf{\mathbf{x}}%
\global\long\def\ybf{\mathbf{y}}%
\global\long\def\zbf{\mathbf{z}}%
\global\long\def\dbf{\mathbf{d}}%
\global\long\def\Wbf{\mathbf{W}}%
\global\long\def\Abf{\mathbf{A}}%
\global\long\def\Gbf{\mathbf{G}}%
\global\long\def\Jbf{\mathbf{J}}%
\global\long\def\Kbf{\mathbf{K}}%
\global\long\def\Ubf{\mathbf{U}}%
\global\long\def\Vbf{\mathbf{V}}%
\global\long\def\Pbf{\mathbf{P}}%
\global\long\def\Ibf{\mathbf{I}}%
\global\long\def\Ebf{\mathbf{E}}%
\global\long\def\sbf{\mathbf{s}}%
\global\long\def\Mbf{\mathbf{M}}%
\global\long\def\Nbf{\mathbf{N}}%
\global\long\def\Dbf{\mathbf{D}}%
\global\long\def\Qbf{\mathbf{Q}}%
\global\long\def\Lbf{\mathbf{L}}%
\global\long\def\Pbf{\mathbf{P}}%
\global\long\def\Xbf{\mathbf{X}}%
\global\long\def\Ybf{\mathbf{Y}}%
\global\long\def\Bbf{\mathbf{B}}%
\global\long\def\Tbf{\mathbf{T}}%
\global\long\def\Hbf{\mathbf{H}}%
\global\long\def\Sbf{\mathbf{S}}%
\global\long\def\zerobf{\mathbf{0}}%
\global\long\def\onebf{\mathbf{1}}%
% \global\long\def\inftybf{\mathbf{\infty}}%

% Use bold symbol for vector and matrix

\global\long\def\abm{\bm{a}}%
\global\long\def\bbm{\bm{b}}%
\global\long\def\cbm{\bm{c}}%
\global\long\def\dbm{\bm{d}}%
\global\long\def\ebm{\bm{e}}%
\global\long\def\fbm{\bm{f}}%
\global\long\def\gbm{\bm{g}}%
\global\long\def\hbm{\bm{h}}%
\global\long\def\pbm{\bm{p}}%
\global\long\def\qbm{\bm{q}}%
\global\long\def\rbm{\bm{r}}%
\global\long\def\sbm{\bm{s}}%
\global\long\def\tbm{\bm{t}}%
\global\long\def\ubm{\bm{u}}%
\global\long\def\vbm{\bm{v}}%
\global\long\def\wbm{\bm{w}}%
\global\long\def\xbm{\bm{x}}%
\global\long\def\ybm{\bm{y}}%
\global\long\def\zbm{\bm{z}}%
\global\long\def\Abm{\bm{A}}%
\global\long\def\Bbm{\bm{B}}%
\global\long\def\Cbm{\bm{C}}%
\global\long\def\Dbm{\bm{D}}%
\global\long\def\Ebm{\bm{E}}%
\global\long\def\Fbm{\bm{F}}%
\global\long\def\Gbm{\bm{G}}%
\global\long\def\Hbm{\bm{H}}%
\global\long\def\Ibm{\bm{I}}%
\global\long\def\Jbm{\bm{J}}%
\global\long\def\Lbm{\bm{L}}%
\global\long\def\Obm{\bm{O}}%
\global\long\def\Pbm{\bm{P}}%
\global\long\def\Qbm{\bm{Q}}%
\global\long\def\Rbm{\bm{R}}%
\global\long\def\Ubm{\bm{U}}%
\global\long\def\Vbm{\bm{V}}%
\global\long\def\Wbm{\bm{W}}%
\global\long\def\Xbm{\bm{X}}%
\global\long\def\Ybm{\bm{Y}}%
\global\long\def\Zbm{\bm{Z}}%
\global\long\def\lambm{\bm{\lambda}}%
\global\long\def\alphabm{\bm{\alpha}}%
\global\long\def\albm{\bm{\alpha}}%
\global\long\def\taubm{\bm{\tau}}%
\global\long\def\rhobm{\bm{\rho}}%
\global\long\def\rhobf{\bm{\rho}}%
\global\long\def\mubm{\bm{\mu}}%
\global\long\def\inftybm{\bm{\infty}}%
\global\long\def\yrm{\mathrm{y}}%